\documentclass{amsart}
\usepackage{amsmath,amssymb,amsthm,graphicx,epsfig,float,url}
\usepackage[colorlinks=true,citecolor={Plum},linkcolor={Periwinkle}]{hyperref}
\usepackage{pdfsync}
\usepackage[usenames, dvipsnames]{xcolor}
\usepackage{tikz}
\usepackage{subfig}
\usepackage{bbm}
\usepackage{stmaryrd}
\usepackage{amssymb}
\usepackage{mathrsfs}  
\usepackage{caption}
\usepackage{float}
\usepackage{esint}
\usepackage{biblatex}
\usepackage{dsfont}

\usepackage{mathtools} 
\usepackage{tcolorbox} 
\usepackage{mleftright} 
\usepackage{cleveref} 
\usepackage{braket} 
\usepackage{enumitem} 

\usepackage{xpatch}
\makeatletter
\newcounter{proofpart}
\xpretocmd{\proof}{\setcounter{proofpart}{0}}{}{}
\newcommand{\proofpart}[1]{%
  \par
  \addvspace{\medskipamount}%
  \stepcounter{proofpart}%
  \noindent\emph{Step \theproofpart: #1}\par\nobreak\smallskip
  \@afterheading
}
\makeatother %
\newcommand{\R}{\textnormal{I\kern-0.21emR}}
\newcommand{\N}{\textnormal{I\kern-0.21emN}}

\renewcommand{\geq}{\geqslant}
\renewcommand{\leq}{\leqslant}

\def\e{{\varepsilon}}

\allowdisplaybreaks

\def\YYint#1#2#3{{\setbox0=\hbox{$#1{#2#3}{\iint}$}
    \vcenter{\hbox{$#2#3$}}\kern-.51\wd0}}
 
\usepackage[dvipsnames]{xcolor}

\newtheorem{theorem}{Theorem}

\newtheorem{material}{material}
\newtheorem{proposition}[material]{Proposition}

\newtheorem{definition}[material]{Definition}
\newtheorem{lemma}[material]{Lemma}

\newtheorem{remark}[material]{Remark}

\def\O{{\Omega}}

\def\n{{\nabla}}

\def\p{{\varphi}}

\def\T{{\mathbb T^2}}

\usepackage{xargs}
 \usepackage[colorinlistoftodos,textsize=small]{todonotes}
 \newcommandx{\christian}[2][1=]{\todo[linecolor=red,backgroundcolor=red!25,bordercolor=red,#1]{#2}}
 \newcommandx{\laura}[2][1=]{\todo[linecolor=blue,backgroundcolor=blue!25,bordercolor=blue,#1]{#2}}
 \newcommandx{\info}[2][1=]{\todo[linecolor=green,backgroundcolor=green!25,bordercolor=green,#1]{#2}}
 \newcommandx{\improvement}[2][1=]{\todo[linecolor=yellow,backgroundcolor=yellow!25,bordercolor=yellow,#1]{#2}}
 
  \newcommandx{\biblio}[2][1=]{\todo[linecolor=blue,backgroundcolor=magenta!25,bordercolor=blue,#1]{#2}}

 \numberwithin{equation}{section}

\begin{document}

\title[Torsion thresholding]{Convergence of the thresholding scheme for energy minimisation}

\maketitle

\begin{center}{Lorenzo Ferreri \footnote{ETH Z\"{u}rich,
Department of Mathematics,
HG FO 28.7,
R\"{a}mistrasse 101,8092 Zurich,
Switzerland}, Idriss Mazari-Fouquer\footnote{CEREMADE, UMR CNRS 7534, Universit\'e Paris-Dauphine, Universit\'e PSL, Place du Mar\'echal De Lattre De Tassigny, 75775 Paris
cedex 16, France (\texttt{mazari@ceremade.dauphine.fr})}}\end{center}
\date{ \today}

\begin{abstract}
We prove the convergence of the thresholding algorithm for energy minimisation, also dubbed ``rearrangement algorithm" in the literature. Our approach relies on a minimising movement interpretation of the scheme, which leads to considering \L ojasiewicz inequalities approaches.
\end{abstract}

\textbf{Keywords:} Optimal control, numerical methods, \L ojasiewicz inequalities.

\textbf{Acknowledgement:} The interpretation of the thresholding scheme as a $W^{-1,2}$ minimising movement was suggested (independently) by Antonin Chambolle and Tim Laux, whom I. M-F warmly thanks. I. M-F is partially supported by the ANR STOIQUES grant.

\textbf{LLM Statement:} AI (specifically, ChatGPT, provided under the OpenAI for Academic Research Program) was used in the last stages of writing the paper to check English and mathematical typos; this allowed us to correct minor inconsistencies in some of the proofs without impacting the results or ideas. All ideas were developed without AI assistance. The authors take full responsibility for the contents of the paper.

\section{Introduction}
\subsection{The thresholding scheme for torsion minimisation: a presentation}
\subsubsection{The optimal control problem}
The goal of this paper is to contribute to the numerical analysis of approximation schemes in optimal control theory by focusing on the \emph{thresholding scheme}. Here, we study in detail the case of energy minimisation in domains.

The problem under consideration is the following: let $\T$ denote the torus with $|\T|=1$,  define the admissible set of controls $\mathcal M$ as 
\[ \mathcal M:=\left\{m\in L^\infty(\T):\, 0\leq m\leq 1\text{a.e.},\, \int_\T m=V\right\}\]  for some $V\in (0;|\T|)$ and let, for any $m\in \mathcal M$, $w_m$ denote the unique solution to 
\begin{equation}\label{Eq:Torsion}\begin{cases}
-\Delta w_m=m-\fint_\T m&\text{ in }\T,\, 
\\ \int_\T w_m=0.\end{cases}\end{equation}We define the energy of $m$ as the quantity 
\[ F(m):=\frac12\int_\T |\n w_m|^2-\int_\T mw_m.\] The optimal control problem is 
\begin{equation}\label{Eq:PvTorsion}
\min_{m\in \mathcal M} F(m).\end{equation}This problem can be considered a test-case for a lot of optimal control problems, and can be seen as a linearisation of the composite membrane problem, which has been studied at length \cite{CasadoDiaz2,zbMATH05204068,Colasuonno2019,Cox1990,zbMATH05311233,zbMATH05505659,zbMATH01631054,zbMATH01588525}. For instance, one can show by a straightforward concavity argument the following bang-bang property: any solution of \eqref{Eq:PvTorsion} writes $m^*=\mathds 1_E$ for some $E\subset \T$; to fix terminology, we introduce the following definition:
\begin{definition}[Optimal set]
We say that $E\subset \T$ is an optimal set for \eqref{Eq:PvTorsion} if $\mathds 1_E$ is a solution of \eqref{Eq:PvTorsion}. 
\end{definition}
Given the importance of characteristic functions in the upcoming analysis, we use the following notational conventions: for any $E\subset \T$, we let
\begin{equation}\label{Eq:Def} w_E:=w_{\mathds 1_E}\end{equation} and we set 
\begin{equation}\label{Eq}\mathcal F(E):=F(\mathds 1_E).\end{equation}

The numerical approximation of minimisers is often done using the so-called ``thresholding scheme", which relies on optimality conditions for \eqref{Eq:PvTorsion}. An application of the bathtub principle \cite{zbMATH01601796} shows that if $E$ is an optimal set, then
\begin{equation}\label{Eq:OCTorsion} E=\{w_E>c_E\}\end{equation} for some $c_E\in \R$, which will be dubbed the Lagrange multiplier associated with the constraints; the thresholding scheme consists of a fixed point iteration on these conditions:
\begin{itemize}
\item Start from $m_0\in \mathcal M_0$.
\item For any $k\geq 0$, let $w_k:=w_{m_k}$ and compute 
\[ E_{k+1}:=\left\{w_k>c_k\right\}\] where $c_k$ is chosen to ensure $|E_{k+1}|=V$--to keep the presentation light, we assume at this stage that this level set is uniquely defined.
\item Set $m_{k+1}:=\mathds 1_{E_{k+1}}$.
\end{itemize}
There are two key interpretations of this method:
\begin{enumerate}
\item The first one is as a constrained steepest descent method, as indeed $m_{k+1}$ can be characterised as 
\[ m_{k+1}\in\underset{m\in \mathcal M}{\mathrm{arg min }} \,\dot{F}(m_k)(m-m_k).\]
\item The second one is as a minimising movement scheme, by observing that $m_{k+1}$ can be characterised as 
\begin{equation}\label{Eq:MM}
m_{k+1}\in\underset{m\in \mathcal M}{\mathrm{arg min }}\left(F(m)+\frac12\Vert m-m_k\Vert_{W^{-1,2}(\T)}^2 \right)\end{equation} where 
\[ \forall f\in W^{-1,2}(\T),\, \int_\T f=0,\, \Vert f\Vert_{W^{-1,2}(\T)}^2=\int_\T |\n w_f|^2.\]\end{enumerate}
The variational characterisation \eqref{Eq:MM} has the following simple consequence: 
\[ \forall k \in \N,\, F(m_{k+1})+\frac12\Vert m_{k+1}-m_k\Vert_{W^{-1,2}(\T)}^2\leq F(m_k),\] which in turn implies
\[ \sum_{k=0}^\infty \Vert m_{k+1}-m_k\Vert_{W^{-1,2}(\T)}^2<\infty.\] This is not enough to conclude regarding the convergence of the method, but \eqref{Eq:MM} is a good indication that gradient flows inspired technique can prove useful in this context.

The thresholding algorithm and its generalisation have been used systematically in a lot of optimal control problems \cite{zbMATH07363986,zbMATH07310945,zbMATH07155098,zbMATH06690453,zbMATH07301284,zbMATH07605268,zbMATH08079247}, but its convergence remained open except in two specific cases (with Dirichlet boundary conditions, but this is immaterial here): in \cite{zbMATH07301284}, it is shown that in the one-dimensional case there is linear convergence to a maximiser--the proof uses explicit computations. In \cite{zbMATH08079247}, convergence (without rate) is proved for large enough $V$'s. The proof of \cite{zbMATH08079247}, which is most relevant here, essentially relies on proving that, for large enough volume constraints, shapes satisfying \eqref{Eq:OCTorsion}  are in fact strongly stable (in the sense that some second-order optimality conditions are satisfied in a strong sense), which in turn yields the fact that  critical shapes  are isolated. The rest of the proof is an infinite-dimensional adaptation of the proof that gradient methods converge when critical points are isolated.

In this short note, we prove that, in dimension 2, the method converges around smooth local minimisers, without any strong stability or isolatedness assumption. In dimension 2, regularity results which we recall in Remark \ref{Re:Dimension} allow to conclude regarding the convergence around any local $W^{-1,2}$ minimiser.

\subsection{Main theorem} We first give the definition of a local minimiser:
\begin{definition}\label{De:LocalMin}
Let $E$ be a critical shape in the sense that 
\[ E=\{w_E>c\}, \partial E=\{w_E=c\},\] and assume that $\Sigma:=\partial E$ is analytic and has a finite number of connected components. We say that $E$ is a local minimiser if the following holds: there exists $\delta>0$ such that, for any set $E'\subset \T$ with $|E'|=|E|=V$ whose boundary can be represented as 
\[ \partial E'=\{x+\p(x)\nu(x),\, x\in \Sigma\}\] for some $\p\in \mathscr C^{1,\alpha}(\Sigma)$ satisfying 
\[ \Vert \p\Vert_{\mathscr C^{1,\alpha}}\leq \delta\] there holds 
\[\mathcal F(E)\leq \mathcal F(E'). \]
All such sets $E'$ are called admissible normal deformations of $E$ (or simply normal deformations of $E$ when the condition $|E'|=V$ is not imposed); for a given $\p\in \mathscr C^{1,\alpha}(\Sigma)$, the set whose boundary is given by $\{x+\p(x)\nu(x),\, x\in \Sigma\}$ is denoted $E_\p$.
\end{definition}

The main theorem of this paper is the following:
\begin{theorem}\label{Th:Main}
Let $E$ be a local minimiser in the sense of Definition \ref{De:LocalMin}. There exists $\e,\, \delta>0$ such that the following holds: for any initialisation $m_0\in \mathcal M$ such that
\[ \Vert m_0-\mathds 1_E\Vert_{W^{-1,2}(\T)}\leq \e,\]there exists $E_\infty$ such that, writing $m_\infty=\mathds 1_{E_\infty}$, the following hold:
\begin{enumerate}
\item $m_k\underset{k\to \infty}\rightarrow m_\infty$ strongly in $L^1$, with either an algebraic or an exponential rate,
\item $\partial E_\infty$ is a $\mathscr C^{1,\alpha}$ graph over $\partial E$, meaning that 
\[ \partial E_\infty= \{x+\p(x)\nu(x),\, x\in \partial E\}\] for some $\p\in \mathscr C^{1,\alpha}(\partial E)$, and 
\[ \Vert \p\Vert_{\mathscr C^{1,\alpha}}\leq \delta.\]
\item $F(E_\infty)=F(E)$.
\end{enumerate}
\end{theorem}
\begin{remark}\label{Re:Dimension}
Several remarks are in order:
\begin{enumerate}
\item This theorem applies, in particular, to local $W^{-1,2}$ minimisers of the torsion functional. Indeed, in 2d, such local minimisers satisfy the smoothness requirements \cite{zbMATH05505659,arXiv:2605.00694,zbMATH05129536}. For a recent overview of the regularity theory for such functionals, we refer to \cite{arXiv:2605.00694}.
\item The convergence regime (algebraic or exponential) will depend on the \L ojasiewicz exponent at the optimal shape, as is already the case for (standard) gradient descent.
\end{enumerate}
\end{remark}

\subsection{Related works}
As we mentioned, the minimising movement interpretation \eqref{Eq:MM} has led us to considering gradient flows-type approaches to this problem. In particular, inspired by recent works in the study of the Mean Curvature Flow \cite{zbMATH07657584,zbMATH07649233}, the approach we propose relies in a crucial capacity on the development of suitable \L ojasiewicz inequalities for the torsion functional, as well as analysis of the thresholding steps that was initiated in \cite{zbMATH08079247} to prove that \L ojasiewicz inequalities for normal deformations of the optimal set $E$ (\emph{i.e.} for competitors whose boundary writes as a graph) suffice. The rest of the proof is then a standard application of the techniques usually employed in the analysis of gradient descent for analytic non-linearities, and we refer to \cite{zbMATH06489660} for a general introduction to the use of these inequalities. 

\subsection{Strategy of proof and plan of the paper}
 In Section \ref{Se:Thresholding}, we first show that the thresholding step provides normal deformations of the reference configuration $E$; this is done using the ideas of \cite{zbMATH07562635}. In Section \ref{Se:Lojaciewicz}, we discuss the \L ojasiewicz inequality for normal deformations of $E$; this relies on the Lyapunov-Schmidt reduction approach to \L ojasiewicz inequalities as initiated by Simon \cite{zbMATH03875850}. Section \ref{Se:Conclusion} contains the conclusion of the proof and essentially follows the usual steps of convergence for gradient descent.

\section{Well-posedness of the thresholding step}\label{Se:Thresholding}
We begin with the fact that the thresholding step generates graph deformations of the reference configuration $E$. First, observe that from the assumed regularity of $\partial E$ and the strong maximum principle,
\begin{equation}\label{Eq:InfGradient}
\min_{\partial E}|\n w_E|>0.\end{equation} We let $c_E$ be such that 
\[ \partial E=\{w_E=c_E\}.\] Second, observe that by elliptic regularity
\begin{equation}\label{Eq:Sobolev}
\forall \alpha \in (0;1),\, \sup_{m\in \mathcal M}\Vert w_m\Vert_{\mathscr C^{1,\alpha}(\T)}<+\infty.\end{equation}

The main proposition of this section is the following:
\begin{proposition}\label{Pr:ThresholdingStep}
There exist two constants $\eta_0,\, \eta_1>0$ such that the following holds: for any $m\in \mathcal M$ satisfying 
\[ \Vert m-\mathds 1_E\Vert_{W^{-1,2}(\T)}\leq \eta_0\] the Lagrange multiplier $c_m$ such that 
\[ |\{w_m>c_m\}|=V\] is uniquely defined, and 
\[ \{w_m>c_m\}=E_{\p_m}\] for some $\p_m\in \mathscr C^{1,\alpha}(\partial E)$ with 
\[ \Vert \p_m\Vert_{\mathscr C^{1,\alpha}(\partial E)}\leq \eta_1.\] Finally, the family 
$\{\p_m,\, m\in \mathcal M,\, \Vert m-\mathds 1_E\Vert_{W^{-1,2}(\T)}\leq \eta_0\}$ is bounded in $\mathscr C^{1,\alpha}$.
\end{proposition}
In other words, the thresholding step of the thresholding method only selects normal deformations of the optimal set; this fact was at the heart of the selection principle developed by one of the authors in \cite{zbMATH07249323}.

\begin{proof}[Proof of Proposition \ref{Pr:ThresholdingStep}]
We let $m\in W^{-1,2}(\T)$ and let $m_+$ denote the next iteration in the thresholding scheme, defined as a solution of \eqref{Eq:MM}.  We first prove that if $\Vert m-\mathds 1_E\Vert_{W^{-1,2}(\T)}$ is small enough, $m_+$ is uniquely defined. First, we notice that any solution $m_+$ of \eqref{Eq:MM} satisfies 
\[ \mathds 1_{\{w_m>c_m\}}\leq m_+\leq \mathds 1_{\{w_m\geq c_m\}}\] where $c_m$ is chosen to ensure that 
\[ |\{w_m>c_m\}|\leq V\leq |\{w_m\geq c_m\}|.\] Let us now show that
\begin{equation}\label{Eq:ContinuityLagrange}
\left|c_m-c_E\right|\leq \Vert w_m-w_E\Vert_{L^\infty(\T)}.\end{equation}
From the inclusion
\[\forall \epsilon>0,\, \{w_m\geq \Vert w_m-w_E\Vert_{L^\infty(\T)}+c_E+\epsilon\}\subset \{w_E\geq c_E+\e\}
\] and the fact that 
\[|\{w_E\geq c_E+\epsilon\}|<V\] we deduce that 
\[ c_m\leq c_E+\Vert w_m-w_E\Vert_{L^\infty(\T)}.\] Similarly, we obtain 
\[ c_m\geq c_E-\Vert w_m-w_E\Vert_{L^\infty(\T)}\] and this concludes the proof. From \eqref{Eq:Sobolev}--\eqref{Eq:InfGradient} we deduce that for any $\eta>0$ small enough \[\min_{\Vert m-\mathds 1_E\Vert_{W^{-1,2}(\T)}\leq \eta}\min_{w_m=c_m}|\n w_m|>0.\] In particular, for any $\eta>0$ small enough and any $m$ such that $\Vert m-\mathds 1_E\Vert_{W^{-1,2}(\T)}\leq \eta$
\[ |\{w_m=c_m\}|=0\] and so $m_+$ is uniquely defined.

Now, fix $d>0$  and set 
\[ \Sigma_d:=\{x\in \T:\, \mathrm{dist}(x,\partial E)\leq d\}.\] For $d>0$ small enough 
\[ \min_{\Sigma_d}|\n w_m|>0.\] Up to reducing $d$, we can also guarantee that $w_m$ is monotone along each transverse fiber, in the sense that 
\[ \min_{x\in \partial E}\min_{t\in [-d;d]} \left|\langle \n w_E(x+t\nu(x)),\nu\rangle\right|>0\] so that, up to reducing $\eta>0$, we obtain the existence of $\eta_0>0,\, \eta_0\leq \eta$ such that 
\[\sup_{m:\Vert m-\mathds 1_E\Vert_{W^{-1,2}(\T)}\leq \eta_0} \min_{x\in \partial E}\min_{t\in [-d;d]} \langle \n w_m(x+t\nu(x)),\nu\rangle<0.\] This implies that $\{w_m=c_m\}$ is a $\mathscr C^{1,\gamma}$ graph over $\partial E$ for any $\gamma\in (0;1)$ and, consequently, a $\mathscr C^{1,\alpha}(\partial E)$ graph over $\partial E$ for any $\alpha \in (0;1)$.
\end{proof}
In particular, we deduce the following: for any initial guess $m_0$ such that 
\[ \Vert m_0-\mathds 1_E\Vert_{W^{-1,2}(\T)}\leq \eta_0,\] and as long as $\Vert m_k-\mathds 1_E\Vert_{W^{-1,2}(\T)}\leq \eta_0$,  $m_k=\mathds 1_{E_{\p_k}}$ for some uniformly bounded (in all $\mathscr C^{1,\alpha}$ spaces) function $\p_k$. 

We also deduce the following uniform Poincar\'e inequality:
\begin{proposition}\label{Pr:Poincare}
Let $\eta_0>0$ be as in Proposition \ref{Pr:ThresholdingStep}. There exist a constant $C$ such that the following holds: for any $m$ such that 
\[ \Vert m-\mathds 1_E\Vert_{W^{-1,2}(\T)}\leq \eta_0\] let $m_+$ denote the thresholding step starting from $m$, and write $m_+=\mathds 1_{E_+}$. Then for any $u\in W^{1,2}(\T)$ there holds
\[ \left\Vert u-\frac1{|\partial E_+|}\int_{\partial E_+} u\right\Vert_{L^2(\partial E_+)}\leq C\Vert u\Vert_{W^{1,2}(\T)}.\]
\end{proposition}

\section{\L ojasiewicz inequality for the torsion functional}\label{Se:Lojaciewicz}
We now move on to the \L ojasiewicz inequality for the torsion functional, on normal deformations of the set $E$:
\begin{proposition}\label{Pr:Lojaciewicz}
Let $E$ be a local minimiser of $F$ in the sense of Definition \ref{De:LocalMin}. There exist a constant $C>0$ and $\theta\in\left[\frac12;1\right)$ such that, for any $\p\in \mathscr C^{1,\alpha}(\partial E)$ small enough, if $|E_\p|=|E|$, then there holds
\begin{equation}\label{Eq:Loja}
\left| F(E_\p)-F(E)\right|^\theta\leq C \left\Vert w_{E_\p}-\frac1{|\partial E_\p|}\int_{\partial E_\p}w_{E_\p}\right\Vert_{L^2(\partial E_\p)}.
\end{equation}
\end{proposition}
Proposition \ref{Pr:Lojaciewicz} is a consequence of a generalisation of the Simon-\L ojasiewicz inequality \cite{zbMATH03875850}; more specifically, we rely on \cite[Theorem 3]{zbMATH07244587}, which is better suited for handling the two-norms discrepancy, a common problem in shape differentiation, in a systematic way.

 To prove  Proposition \ref{Pr:Lojaciewicz} we need to recall basic facts about shape derivatives of the functional and of the solution mapping $\O\mapsto w_\O$.  Recall that $\partial E$ is a finite union of analytic submanifolds, and that, for any $\p\in \mathscr C^{1,\alpha}(\partial E)$,  $E_\p$  is the set whose boundary is given by $\{x+\p(x)\nu(x),\, x\in \Sigma\}$ or, alternatively, 
\[ E_\p=(\mathrm{Id}+\p\nu)E\] for some smooth extension of $\nu,\, \p$. In order to compute the G\^ateaux derivatives of $\p\mapsto w_{E_\p}$, let us recall the following change of variables formula: for any $v\in W^{1,2}(\T)$, there holds 
\begin{equation}\label{Eq:Change}
\int_{E_\p}v=\int_E v+\int_{\partial E}\int_0^{\p(x)} v(x+s\nu(x))(1+\kappa(x)s)dsdx.\end{equation}
\begin{lemma}\label{Le:Differentiability}
\begin{enumerate}
\item There holds
\[ \left\Vert |\n w_E|\right\Vert_{\mathscr C^{1,\alpha}(\partial E)}<\infty.\]
\item There holds, for any $\eta>0$ small enough, 
\[\sup_{\Vert \p\Vert_{\mathscr C^{1,\alpha}(\partial E)}\leq \eta} \Vert\n w_{E_\p}\circ(\mathrm{Id}+\p \nu)\Vert_{\mathscr C^{1,\alpha}(\partial E)}<\infty.\]
\item The map $S:\mathscr C^{1,\alpha}(\partial E)\ni \p\mapsto w_{E_\p}\in W^{1,2}(\T)$ is differentiable and, for any $\p,\, \psi$, letting $w_{E_\p}'[\psi]$ denote the G\^ateaux derivative of $S$ at $\p$ in the direction $\psi$, there holds 
\[  w_{E_\p}'[\psi]\circ(\mathrm{Id}+\p\nu)\in \mathscr C^{1,\alpha}(\partial E).\]
\end{enumerate}
$\hat w_{E_\p}:=w_{E_\p}\circ (\mathrm{Id}+\p \nu)$\end{lemma}

\begin{proof}[Proof of Lemma \ref{Le:Differentiability}]\begin{enumerate}
\item Observe that  $q_i=\partial_i w_E$ solves in a weak sense 
\[\forall v\in W^{1,2}(\T),\,  \int_\T \langle \n q_i,\n v\rangle =-\int_{\partial E}v \nu_i\] whence  from  \cite[Theorem 1.2]{zbMATH07403657} and \eqref{Eq:InfGradient} the required regularity follows.  \item We introduce
 \[ T_\p:=(\mathrm{Id}+\p \nu),\, A_\p=|\det(DT_\p)|\cdot ((DT_\p)^TDT_\p)^{-1}.\] For any $i$, the function
\[ q_i:=\left(\partial_iw_{E_\p}\right)\circ(\mathrm{Id}+\p\nu),\]  solves, in a weak sense, the following equation: for any $v\in W^{1,2}(\T)$, there holds 
\[\int_\T  \langle A_\p \n q_i,\n v\rangle=-\int_{\partial E}|\det(DT_\p)|\left((DT_\p)^{-T}\nu\right)_iv.
\]In particular, we deduce from  \cite[Theorem 1.2]{zbMATH07403657} that for some constant $C>0$
\[ \Vert q_i\Vert_{\mathscr C^{1,\alpha}(\partial E)}\leq C\left(1+\Vert \p\Vert_{\mathscr C^{1,\alpha}(\partial E)}\right).\]
\item The differentiability of $\p\mapsto w_{E_\p}$ follows from routine arguments \cite{DambrineKateb}; from \eqref{Eq:Change} we deduce that, for any given $(\p,\psi)$, letting $w_{E_\p}'[\psi]$ denote the G\^ateaux derivative at $\p$ in the direction $\psi$, 
\begin{multline*} \forall v \in W^{1,2}(\T),\, \int_\T \langle \n w_{E_\p}'[\psi],\n v\rangle=
\\\int_{\partial E}\left(v(x+\nu(x)\p(x))-\int_\T v\right)(1+\kappa(x)\p(x))\psi(x)dx.\end{multline*}
In particular, introducing 
\[ z_{\p,\psi}':= w_{E_\p}'[\psi]\circ T_\p\] we obtain the following weak equation for $z_{\p,\psi}'$: for any $v\in W^{1,2}(\T)$, 
\begin{equation*}
\int_\T \langle A_\p \n z_{\p,\psi}',\n v\rangle=\int_{\partial E} \left(v-\int_\T |\det(DT_\p)|v \right)(1+\kappa\p)\psi.
\end{equation*}
As $\kappa\in \mathscr C^\infty$ by analyticity of $\partial E$ and $\p\in \mathscr C^{1,\alpha}$ we deduce from \cite[Theorem 1.2]{zbMATH07403657} that
\[ \Vert  z_{\p,\psi}'\Vert_{\mathscr C^{1,\alpha}(\overline E)}+ \Vert  z_{\p,\psi}'\Vert_{\mathscr C^{1,\alpha}\left(\overline{\left(\T\setminus \overline E\right)}\right)}\leq C \Vert \psi\Vert_{\mathscr C^{1,\alpha}(\partial E)}.\] The conclusion follows.
\end{enumerate}
\end{proof}
We can now move on to the proof of the \L ojasiewicz inequality: we consider 
\[ \mathscr F:U\ni \p\mapsto F(E_\p)\] where $U$ is a small enough $\mathscr C^{1,\alpha}$ neighbourhood of 0, and the Lagrangian
\[\mathscr L:U\times \R\ni (\p,\lambda)\mapsto \mathscr F(\p)+\lambda\left(|E_\p|-|E|\right).\] 
\begin{proof}[Proof of Proposition \ref{Pr:Lojaciewicz}] 
The analyticity of $\mathscr L$ in a small enough neighbourhood of $(0,c_E)$ follows from the same arguments as in \cite{DambrineKateb}. In order to keep our notations consistent with those of \cite{zbMATH07244587} we introduce the functional spaces
\[ \mathscr X=\mathscr C^{1,\alpha}(\partial E),\, \mathscr G:=L^2(\partial E).\]
From similar computations to those of Lemma \ref{Le:Differentiability}, the differential of $\mathscr L$ at a given $(\p,\lambda)$ in a direction $(\psi,\mu)$ is given by 
\[ \n \mathscr L(\p,\lambda)[\psi,\mu]=-\int_{\partial E}w_{E_\p}\circ(\mathrm{Id}+\p\nu)(1+\kappa\p)\psi+\lambda\int_{\partial E}\psi(1+\kappa\p)+\mu( |E_\p|-|E|).\] (Observe that $(0,c_E)$ is a critical point of $\mathscr L$ as a consequence of $w_E=c_E$ on $\partial E$). This leads to introducing the gradient operator (still choosing our notations to be consistent with \cite{zbMATH07244587})
\[ \mathscr  M:(\p,\lambda)\mapsto \left( -w_{E_\p}\circ(\mathrm{Id}+\p\nu)(1+\kappa\p) +\lambda(1+\kappa\p),|E_\p|-|E|\right),\] so that 
\[ \n \mathscr L(\p,\lambda)[\psi,\mu]=\langle \mathscr M(\p,\lambda),(\psi,\mu)\rangle\] both for the duality bracket on $\mathscr X$ and for the scalar product on $\mathscr G$.
To apply \cite[Theorem 3]{zbMATH07244587}, we need to check that the differential $\mathscr M':(\mathscr X\times\R)\to(\mathscr X\times\R)'$ extends to a continuous operator $\mathscr M':(\mathscr G\times \R)\to( \mathscr G\times\R)'$ (we retain the notation $\mathscr M'$ for this extension), and that $\mathscr M'(0,c_E)$ is a Fredholm operator with index 0 when seen both as an operator on $\mathscr X$ and on $\mathscr G$.

We first note that $\mathscr M'(\p,\lambda)$ is the operator 
\begin{multline*}\mathscr M'(\p,\lambda)[\psi,\mu]\\= \left(\left(\lambda-w_{E_\p}\circ(\mathrm{Id}+\p\nu)\right)\kappa\psi -(1+\kappa\p)w_{E_\p}'[\psi]\circ(\mathrm{Id}+\p\nu)\right.\\\left.-(1+\kappa\p)\langle \n w_{E_\p}\circ(\mathrm{Id}+\p\nu),\nu\rangle\psi+\mu(1+\kappa\p),\int_{\partial E}(1+\kappa\p)\psi\right).\end{multline*}From the regularity results of Lemma \ref{Le:Differentiability}, $\mathscr M'(\p,\lambda)$ is a continuous linear map both on $\mathscr X \times \R$ and on $\mathscr G\times \R$, and $\mathscr M'$, as a function of $(\p,\lambda)$, is continuous in the $\mathscr X \times \R$ and in the $\mathscr G\times \R$ topologies.

Thus, in order to apply \cite[Theorem 3]{zbMATH07244587} we only need to ensure that $\mathscr M'(0,c_E)$ is a Fredholm operator with index 0. First, observe that 
\[ \mathscr M'(0,c_E):(\psi,\mu)\mapsto \left(-w_{E}'[\psi]-\langle \n w_E,\nu\rangle\psi +\mu,\int_{\partial E}\psi\right)=T_0(\psi,\mu)+K_0(\psi,\mu),\] where 
\[ K_0(\psi,\mu)=(-w_E'[\psi],0)\] and 
\[ T_0(\psi,\mu)=(-\langle \n w_E,\nu\rangle \psi+\mu,\int_{\partial E}\psi).\] By the elliptic regularity estimates of Lemma \ref{Le:Differentiability}, $K_0$ is a compact operator. Furthermore, observe that $T_0$ is an isomorphism on $\mathscr X\times \R$. Indeed, letting $(p,m)\in \mathscr X\times \R$, the only $(\psi,\mu)$ such that 
\[ T_0(\psi,\mu)=(p,m)\] is given by 
\[ \mu=\frac{-m+\int_{\partial E}\frac{p}{|\n w_E|}}{\int_{\partial E}\frac1{|\n w_E|}},\, \psi=\frac{p-\mu}{|\n w_E|},\] and $(\psi,\mu)\in \mathscr X\times \R$ as a consequence of the regularity of $|\n w_E|$ given by Lemma \ref{Le:Differentiability}. Thus, 
\[ \mathrm{ind}(\mathscr M'(0,c_E))=\mathrm{ind}(T_0)=0\] when seen as operators on $\mathscr X$. The same proof yields that $\mathscr M'(0,c_E)$ has index 0 when seen as an operator on $\mathscr G$. Consequently, we can apply \cite[Theorem 3]{zbMATH07244587} and deduce that there exist   constants $C>0$, $\theta\in [\frac12;1)$ and  $\eta_0>0$ such that, for any $(\p,\lambda)$ such that $\Vert \p\Vert_{\mathscr C^{1,\alpha}(\partial E)}+|\lambda-c_E|\leq \eta_0$, 
\[ \left| \mathscr L(\p,\lambda)-\mathscr L(0,c_E)\right|^\theta\leq C\left\Vert \mathscr M(\p,\lambda)\right\Vert_{\mathscr G}.\] Take $\p$ such that $|E_\p|=|E|$ so that 
\[ \mathscr L(\p,\lambda)=F(E_\p),\] so that the previous inequality rewrites 
\[ |F(E_\p)-F(E)|^\theta\leq C \left\Vert \mathscr M(\p,\lambda)\right\Vert_{\mathscr G},\] and
 \[\left\Vert \mathscr M(\p,\lambda)\right\Vert_{\mathscr G}=\left\Vert(1+\kappa\p)\left(\lambda -w_{E_\p}\circ(\mathrm{Id}+\p\nu)\right)\right\Vert_{L^2(\partial E)}.\]
 We note that (in the following inequalities, the constant $C$ only depends on $\Vert \p\Vert_{\mathscr C^{1,\alpha}(\partial E)}$):
 \begin{align*}
 \left\Vert(1+\kappa\p)\left(\lambda -w_{E_\p}\circ(\mathrm{Id}+\p\nu)\right)\right\Vert_{L^2(\partial E)}^2&=\int_{\partial E}(1+\kappa\p)^2(\lambda-w_{E_\p}\circ(\mathrm{Id}+\p\nu))^2
 \\&\leq C \int_{\partial E_\p} (\lambda-w_{E_\p})^2,
 \end{align*}
 whence the conclusion by taking $\lambda=\frac1{|\partial E_\p|}\int_{\partial E_\p}w_{E_\p}$.
\end{proof}

\section{Proof of Theorem \ref{Th:Main}}\label{Se:Conclusion}
The proof of Theorem \ref{Th:Main} is a standard adaptation of the proof of convergence of gradient descent for functions satisfying a Polyak-\L ojasiewicz inequality \cite{zbMATH05028985}; here, the subtlety is that we first derive convergence in the $W^{-1,2}$ topology, before (with a simple argument in order to retain convergence rates) passing to the $L^1$ topology.

\begin{proof}[Proof of Theorem \ref{Th:Main}]
We begin with convergence in $W^{-1,2}$ of the sequence of iterates; to do so, we follow the approach of \cite{zbMATH06145973}. We first need to ensure that, if $\Vert m_0-\mathds 1_E\Vert_{W^{-1,2}(\T)}$ is small enough, the sequence $\{m_k\}_{k\in \N}$ remains in a neighbourhood where the Polyak-\L ojasiewicz inequality is satisfied.  Thus, let $\eta>0$ be such that \eqref{Eq:Loja} holds in for any $\Vert \p\Vert_{\mathscr C^{1,\alpha}(\partial E)}\leq \eta$. We claim that for some $\eta'>0$, for any $m_0$ such that $\Vert m_0-\mathds 1_E\Vert_{W^{-1,2}(\T)}\leq \eta'$, $\sup_{k\in \N}\Vert m_k-\mathds 1_E\Vert_{W^{-1,2}(\T)}\leq \eta$.

To obtain this inequality, assume that for any $k\in \{0,\dots,N\}$, $\Vert m_k-\mathds 1_E\Vert_{W^{-1,2}(\T)}\leq \eta$. First, it follows from \eqref{Eq:MM} that there holds, for any $k\in\{0,\dots,N\}$, 
\begin{equation}\label{Eq:Descent} F(E_{k})-F(E_{k+1})\geq \frac{\Vert m_{k+1}-m_k\Vert_{W^{-1,2}(\T)}^2}2.\end{equation}
Second, observe the following: from Proposition \ref{Pr:Lojaciewicz}, for any $k\in\{0,\dots,N\}$
\[ (F(E_{k+1})-F(E))^\theta\leq C\left\Vert w_{E_{k+1}}-\frac1{|\partial E_{k+1}|}\int_{\partial E_{k+1}} w_{E_{k+1}}\right\Vert_{L^2(\partial E_{k+1})},\] which gives, for any $c\in \R$, 
\[  (F(E_{k+1})-F(E))^\theta\leq C \Vert w_{E_{k+1}}-c\Vert_{L^2(\partial E_{k+1})}.\] As $w_{E_k}$ is, by definition, constant on $\partial E_{k+1}$, say $w_{E_k}=c_k$, we deduce from the uniform Poincar\'e inequality (see Proposition \ref{Pr:Poincare}) that 
\begin{equation}\label{Eq:L} (F(E_{k+1})-F(E))^\theta\leq C \Vert w_{E_{k+1}}-w_{E_k}\Vert_{W^{1,2}(\T)}\leq C\Vert m_{k+1}-m_k\Vert_{W^{-1,2}(\T)}.\end{equation}
Now, introduce, to alleviate notations, 
\[ f_k:=F(E_k)-F(E)\geq 0.\] By concavity, 
\[ f_k^{1-\theta}-f_{k+1}^{1-\theta}\geq (1-\theta)f_k^{-\theta}(f_{k}-f_{k+1}).\] From \eqref{Eq:Descent} this gives, for some constant $c>0$ that only depends on $\theta$,
\[ f_{k}^{1-\theta}-f_{k+1}^{1-\theta}\geq c f_k^{-\theta}\Vert m_{k+1}-m_k\Vert_{W^{-1,2}(\T)}^2\] which, combined with \eqref{Eq:L}, finally yields (for a different constant $c$ that does not depend on $k$)
\[ f_{k}^{1-\theta}-f_{k+1}^{1-\theta}\geq c\frac{\Vert m_{k+1}-m_k\Vert_{W^{-1,2}(\T)}^2}{\Vert m_k-m_{k-1}\Vert_{W^{-1,2}(\T)}}. \]

In turn, from the Young inequality, we deduce \begin{align*}\Vert m_{k+1}-m_k\Vert_{W^{-1,2}(\T)}^2& \leq C\left(f_k^{1-\theta}-f_{k+1}^{1-\theta}\right)\Vert m_k-m_{k-1}\Vert_{W^{-1,2}(\T)}
\\&\leq c\left(f_k^{1-\theta}-f_{k+1}^{1-\theta}\right)+\frac12\Vert m_k-m_{k-1}\Vert_{W^{-1,2}(\T)}.
\end{align*}
This gives, upon summation
\[ \sum_{k=0}^N\Vert m_{k+1}-m_k\Vert_{W^{-1,2}(\T)}\leq c (f_0^{1-\theta}+\Vert m_1-m_0\Vert_{W^{-1,2}(\T)}).\]
Now, observe that from Proposition \ref{Pr:ThresholdingStep}
\[ \lim_{\eta'\to 0^+}\sup_{\Vert m_0 -\mathds 1_E\Vert_{W^{-1,2}(\T)}\leq \eta'}\left(\Vert m_1-m_0\Vert_{W^{-1,2}(\T)}+f_0^{1-\theta}\right)=0.\]Also note that if $\eta'>0$ is small enough to ensure that for any $m_0,\, \Vert m_0 -\mathds 1_E\Vert_{W^{-1,2}(\T)}\leq \eta'$,  
\[(1+c)\left(\Vert m_1-m_0\Vert_{W^{-1,2}(\T)}+f_0^{1-\theta}+\sqrt{2f_0}\right)\leq \frac{\eta}2,\] we obtain 
\[ \Vert m_{N+1}-\mathds 1_E\Vert_{W^{-1,2}(\T)}\leq  \eta.\] We thus conclude that if $\eta'$ is small enough, for any $m_0,\, \Vert m_0-\mathds 1_E\Vert_{W^{-1,2}(\T)}\leq \eta'$, the sequence $\{m_k\}_{k\in \N}$ satisfies
\[ \forall k \in \N,\, \Vert m_k-\mathds 1_E\Vert_{W^{-1,2}(\T)}\leq \eta.\] We fix such an $\eta'$.

We obtain from the previous estimates the fact that
\[ \sum_{k=0}^\infty \Vert m_{k+1}-m_k\Vert_{W^{-1,2}(\T)}<\infty,\] which guarantees the convergence of $\{m_k\}_{k\in \N}$ to some $m_\infty$ that writes (from Proposition \ref{Pr:ThresholdingStep}) $m_{\infty}=\mathds 1_{E_{\p_\infty}}$ for some $\p_\infty\in \mathscr C^{1,\alpha}(\partial E)$ and
\[ E_{\p_\infty}=\{w_{E_{\p_\infty}}>c_\infty\}.\] Finally, from Proposition \ref{Pr:ThresholdingStep}, 
\begin{equation}\label{Eq:Gradientinifinit}\inf_{\partial E_{\p_\infty}}| \n w_{E_{\p_\infty}}|>0.\end{equation}

Let us  study the convergence rate of $\{f_k\}_{k\in \N}$ and of $\{m_k\}_{k\in \N}$. As a preliminary note, observe that   from \eqref{Eq:L} we deduce that $F(E_{\p_\infty})=F(E)$ and so we also infer the bound
\begin{equation}\label{Eq:EP} \Vert m_N-m_\infty\Vert_{W^{-1,2}(\T)}\leq c\sum_{k=N}^\infty\Vert m_k-m_{k+1}\Vert_{W^{-1,2}(\T)}\leq \sum_{k=N}^\infty (f_k^{1-\theta}-f_{k+1}^{1-\theta})+\sqrt{2f_N} \leq  c' f_N^{1-\theta}\end{equation}where we used the fact that $\theta\geq\frac12$.

 Coming back to the convergence rate for $\{f_k\}_{k\in \N}$, combining \eqref{Eq:Descent} and \eqref{Eq:L}, we obtain, for some constant $c>0$, 
\[ f_k-f_{k+1}\geq c f_{k+1}^{2\theta}\] so that
\[ f_{k+1}+cf_{k+1}^{2\theta}\leq f_k.\] If $\theta=\frac12$, this gives 
\[ f_k=\underset{k\to \infty}O(\gamma^{-k})\] for some $\gamma>1$, and so 
\[ \Vert m_{k+1}-m_\infty\Vert_{W^{-1,2}(\T)}\leq C \gamma^{-(1-\theta)k}.\] If $\theta\in (1/2;1)$, this yields, for some constant $\gamma=\gamma(\theta)>0$, 
\[ f_k=\underset{k\to \infty}O(k^{-\gamma})\] and so 
\[ \Vert m_{k+1}-m_\infty\Vert_{W^{-1,2}(\T)}\leq C k^{-\gamma(1-\theta)}.\]
In order to go from $W^{-1,2}$ to strong $L^1$ convergence, we rely on the quantitative bathtub principle: from \eqref{Eq:Gradientinifinit}, there exists a constant $c>0$ such that 
\[c |E_k\triangle E_{\p_\infty}|^2\leq \int_\T w_{E_{\p_\infty}}(m_\infty-m_k).\] From the weak formulation of the equations
\begin{align*}
2 \int_\T w_{E_{\p_\infty}}(m_\infty-m_k)&=2\int_\T |\n w_{ E_{\p_\infty}}|^2-2\int_\T\langle \n w_{E_{\p_\infty}},\n w_{E_k}\rangle
\\&=2\left(F(E_k)-F(E_{\p_\infty})\right)+\Vert m_k-m_\infty\Vert_{W^{-1,2}(\T)}^2.
\end{align*}
As $F(E_{\p_\infty})=F(E)$, this gives
\[ c|E_k\triangle E_{\p_\infty}|^2\leq f_k+\Vert m_k-m_\infty\Vert_{W^{-1,2}(\T)}^2\] and we thus conclude that the convergence is exponential in $L^1$ if $\theta=\frac12$, and algebraic else.

\end{proof}

\printbibliography

@article{zbMATH06145973,
	author = {Attouch, Hedy and Bolte, J{\'e}r{\^o}me and Svaiter, Benar Fux},
	doi = {10.1007/s10107-011-0484-9},
	fjournal = {Mathematical Programming. Series A. Series B},
	issn = {0025-5610},
	journal = {Math. Program.},
	language = {English},
	number = {1-2 (A)},
	pages = {91--129},
	title = {Convergence of descent methods for semi-algebraic and tame problems: proximal algorithms, forward-backward splitting, and regularized {Gauss}-{Seidel} methods},
	volume = {137},
	year = {2013},
	zbl = {1260.49048},
	zbmath = {6145973}}

@article{zbMATH05028985,
	author = {Absil, P.-A. and Mahony, R. and Andrews, B.},
	doi = {10.1137/040605266},
	fjournal = {SIAM Journal on Optimization},
	issn = {1052-6234},
	journal = {SIAM J. Optim.},
	language = {English},
	number = {2},
	pages = {531--547},
	title = {Convergence of the iterates of descent methods for analytic cost functions},
	volume = {16},
	year = {2005},
	zbl = {1092.90036},
	zbmath = {5028985}}

@article{zbMATH07403657,
	author = {Dong, Hongjie},
	doi = {10.4208/aam.OA-2020-0002},
	fjournal = {Annals of Applied Mathematics},
	issn = {2096-0174},
	journal = {Ann. Appl. Math.},
	language = {English},
	number = {1},
	pages = {22--30},
	title = {A simple proof of regularity for {{\(C^{1, \alpha}\)}} interface transmission problems},
	volume = {37},
	year = {2021},
	zbl = {1488.35137},
	zbmath = {7403657}}

@article{zbMATH07244587,
	author = {Feehan, Paul M. N. and Maridakis, Manousos},
	doi = {10.1515/crelle-2019-0029},
	fjournal = {Journal f{\"u}r die Reine und Angewandte Mathematik},
	issn = {0075-4102},
	journal = {J. Reine Angew. Math.},
	language = {English},
	pages = {35--67},
	title = {{{\L}}ojasiewicz-{Simon} gradient inequalities for analytic and {Morse}-{Bott} functions on {Banach} spaces},
	volume = {765},
	year = {2020},
	zbl = {1447.58018},
	zbmath = {7244587}}

@article{zbMATH07249323,
	author = {Mazari, Idriss},
	doi = {10.1016/j.jde.2020.06.057},
	fjournal = {Journal of Differential Equations},
	issn = {0022-0396},
	journal = {J. Differ. Equations},
	language = {English},
	number = {11},
	pages = {10181--10238},
	title = {Quantitative inequality for the eigenvalue of a {Schr{\"o}dinger} operator in the ball},
	volume = {269},
	year = {2020},
	zbl = {1448.35135},
	zbmath = {7249323}}

@article{zbMATH03875850,
	author = {Simon, Leon},
	doi = {10.2307/2006981},
	fjournal = {Annals of Mathematics. Second Series},
	issn = {0003-486X},
	journal = {Ann. Math. (2)},
	language = {English},
	pages = {525--571},
	title = {Asymptotics for a class of non-linear evolution equations, with applications to geometric problems},
	volume = {118},
	year = {1983},
	zbl = {0549.35071},
	zbmath = {3875850}}

@article{zbMATH07562635,
	author = {Mazari, Idriss and Ruiz-Balet, Dom{\`e}nec},
	doi = {10.1137/21M1393121},
	fjournal = {SIAM Journal on Mathematical Analysis},
	issn = {0036-1410},
	journal = {SIAM J. Math. Anal.},
	language = {English},
	number = {3},
	pages = {3848--3883},
	title = {Quantitative stability for eigenvalues of {Schr{\"o}dinger} operator, quantitative bathtub principle, and application to the turnpike property for a bilinear optimal control problem},
	url = {basepub.dauphine.psl.eu/handle/123456789/23684},
	volume = {54},
	year = {2022},
	zbl = {1497.35480},
	zbmath = {7562635}}

@incollection{zbMATH06489660,
	author = {Colding, Tobias Holck and Minicozzi, William P. II},
	booktitle = {Regularity and evolution of nonlinear equations. Essays dedicated to Richard Hamilton, Leon Simon, and Karen Uhlenbeck},
	isbn = {978-1-57146-303-6},
	language = {English},
	pages = {63--82},
	publisher = {Somerville, MA: International Press},
	title = {{{\L}}ojasiewicz inequalities and applications},
	year = {2015},
	zbl = {1329.53092},
	zbmath = {6489660}}

@article{zbMATH07657584,
	author = {De Gennaro, Daniele and Kubin, Anna},
	doi = {10.1007/s00526-023-02439-0},
	fjournal = {Calculus of Variations and Partial Differential Equations},
	issn = {0944-2669},
	journal = {Calc. Var. Partial Differ. Equ.},
	language = {English},
	note = {Id/No 103},
	number = {3},
	pages = {39},
	title = {Long time behaviour of the discrete volume preserving mean curvature flow in the flat torus},
	volume = {62},
	year = {2023},
	zbl = {1528.53088},
	zbmath = {7657584}}

@article{zbMATH07649233,
	author = {De Gennaro, Daniele and Kubin, Andrea and Kubin, Anna},
	doi = {10.1016/j.na.2022.113200},
	fjournal = {Nonlinear Analysis. Theory, Methods \& Applications. Series A: Theory and Methods},
	issn = {0362-546X},
	journal = {Nonlinear Anal., Theory Methods Appl., Ser. A, Theory Methods},
	language = {English},
	note = {Id/No 113200},
	pages = {23},
	title = {Asymptotic of the discrete volume-preserving fractional mean curvature flow via a nonlocal quantitative {Alexandrov} theorem},
	volume = {228},
	year = {2023},
	zbl = {1507.35319},
	zbmath = {7649233}}

@article{zbMATH08079247,
	author = {Chambolle, Antonin and Mazari-Fouquer, Idriss and Privat, Yannick},
	doi = {10.1007/s00208-025-03182-x},
	fjournal = {Mathematische Annalen},
	issn = {0025-5831},
	journal = {Math. Ann.},
	language = {English},
	number = {3},
	pages = {4181--4219},
	title = {Stability of optimal shapes and convergence of thresholding algorithms in linear and spectral optimal control problems},
	volume = {392},
	year = {2025},
	zbl = {1578.49003},
	zbmath = {8079247}}

@article{zbMATH07155098,
	author = {Mazari, Idriss and Nadin, Gr{\'e}goire and Privat, Yannick},
	doi = {10.1016/j.matpur.2019.10.008},
	fjournal = {Journal de Math{\'e}matiques Pures et Appliqu{\'e}es. Neuvi{\`e}me S{\'e}rie},
	issn = {0021-7824},
	journal = {J. Math. Pures Appl. (9)},
	language = {English},
	pages = {1--35},
	title = {Optimal location of resources maximizing the total population size in logistic models},
	volume = {134},
	year = {2020},
	zbl = {1433.92038},
	zbmath = {7155098}}

@article{zbMATH07310945,
	author = {Mazari, Idriss and Ruiz-Balet, Dom{\`e}nec},
	doi = {10.1137/20M132818X},
	fjournal = {SIAM Journal on Applied Mathematics},
	issn = {0036-1399},
	journal = {SIAM J. Appl. Math.},
	language = {English},
	number = {1},
	pages = {153--172},
	title = {A fragmentation phenomenon for a nonenergetic optimal control problem: optimization of the total population size in logistic diffusive models},
	volume = {81},
	year = {2021},
	zbl = {1458.35425},
	zbmath = {7310945}}

@article{zbMATH05129536,
	author = {Monneau, R{\'e}gis and Weiss, Georg S.},
	doi = {10.1215/S0012-7094-07-13624-X},
	fjournal = {Duke Mathematical Journal},
	issn = {0012-7094},
	journal = {Duke Math. J.},
	language = {English},
	number = {2},
	pages = {321--341},
	title = {An unstable elliptic free boundary problem arising in solid combustion},
	volume = {136},
	year = {2007},
	zbl = {1119.35123},
	zbmath = {5129536}}

@article{Colasuonno2019,
	author = {Francesca Colasuonno and Eugenio Vecchi},
	doi = {10.1142/s0219199718500190},
	journal = {Communications in Contemporary Mathematics},
	month = feb,
	number = {02},
	pages = {1850019},
	publisher = {World Scientific Pub Co Pte Lt},
	title = {Symmetry in the composite plate problem},
	url = {https://doi.org/10.1142/s0219199718500190},
	volume = {21},
	year = {2019}}

@article{zbMATH07301284,
	author = {Kao, Chiu-Yen and Mohammadi, Seyyed Abbas and Osting, Braxton},
	doi = {10.1007/s10915-020-01389-5},
	fjournal = {Journal of Scientific Computing},
	issn = {0885-7474},
	journal = {J. Sci. Comput.},
	language = {English},
	note = {Id/No 6},
	number = {1},
	pages = {18},
	title = {Linear convergence of a rearrangement method for the one-dimensional {Poisson} equation},
	volume = {86},
	year = {2021},
	zbl = {1459.35096},
	zbmath = {7301284}}

@article{zbMATH07605268,
	author = {Kao, Chiu-Yen and Mohammadi, Seyyed Abbas},
	doi = {10.1007/s00285-022-01817-0},
	fjournal = {Journal of Mathematical Biology},
	issn = {0303-6812},
	journal = {J. Math. Biol.},
	language = {English},
	note = {Id/No 47},
	number = {5},
	pages = {27},
	title = {Maximal total population of species in a diffusive logistic model},
	volume = {85},
	year = {2022},
	zbl = {1501.92114},
	zbmath = {7605268}}

@article{zbMATH06690453,
	author = {Lamboley, Jimmy and Laurain, Antoine and Nadin, Gr{\'e}goire and Privat, Yannick},
	doi = {10.1007/s00526-016-1084-6},
	fjournal = {Calculus of Variations and Partial Differential Equations},
	issn = {0944-2669},
	journal = {Calc. Var. Partial Differ. Equ.},
	language = {English},
	note = {Id/No 144},
	number = {6},
	pages = {37},
	title = {Properties of optimizers of the principal eigenvalue with indefinite weight and {Robin} conditions},
	volume = {55},
	year = {2016},
	zbl = {1366.49004},
	zbmath = {6690453}}

@article{zbMATH05311233,
	author = {Chanillo, Sagun and Kenig, Carlos E.},
	doi = {10.4171/JEMS/127},
	fjournal = {Journal of the European Mathematical Society (JEMS)},
	issn = {1435-9855},
	journal = {J. Eur. Math. Soc. (JEMS)},
	language = {English},
	number = {3},
	pages = {705--737},
	title = {Weak uniqueness and partial regularity for the composite membrane problem},
	url = {www.ems-ph.org/journals/show_pdf.php?issn=1435-9855&vol=10&iss=3&rank=5},
	volume = {10},
	year = {2008},
	zbl = {1154.35096},
	zbmath = {5311233}}

@article{zbMATH05505659,
	author = {Chanillo, Sagun and Kenig, Carlos E. and To, Tung},
	doi = {10.1016/j.jfa.2008.04.015},
	fjournal = {Journal of Functional Analysis},
	issn = {0022-1236},
	journal = {J. Funct. Anal.},
	language = {English},
	number = {9},
	pages = {2299--2320},
	title = {Regularity of the minimizers in the composite membrane problem in {{\(\mathbb R^2\)}}},
	volume = {255},
	year = {2008},
	zbl = {1154.49026},
	zbmath = {5505659}}

@article{DambrineKateb,
	author = {Dambrine, M. and Kateb, D.},
	date = {2011/02/01},
	doi = {10.1007/s00245-010-9111-z},
	id = {Dambrine2011},
	isbn = {1432-0606},
	journal = {Applied Mathematics \& Optimization},
	number = {1},
	pages = {45--74},
	title = {On the Shape Sensitivity of the First Dirichlet Eigenvalue for Two-Phase Problems},
	url = {https://doi.org/10.1007/s00245-010-9111-z},
	volume = {63},
	year = {2011}}

@article{zbMATH07363986,
	author = {Yousefnezhad, Mohsen and Kao, Chiu-Yen and Mohammadi, Seyyed Abbas},
	doi = {10.1137/20M135995X},
	fjournal = {SIAM Journal on Applied Mathematics},
	issn = {0036-1399},
	journal = {SIAM J. Appl. Math.},
	language = {English},
	number = {3},
	pages = {1077--1097},
	title = {Optimal chemotherapy for brain tumor growth in a reaction-diffusion model},
	volume = {81},
	year = {2021},
	zbl = {1472.92098},
	zbmath = {7363986}}

@article{zbMATH01631054,
	author = {Chanillo, Sagun and Grieser, Daniel and Imai, Masaki and Kurata, Kazuhiro and Ohnishi, Isamu},
	doi = {10.1007/PL00005534},
	fjournal = {Communications in Mathematical Physics},
	issn = {0010-3616},
	journal = {Commun. Math. Phys.},
	language = {English},
	number = {2},
	pages = {315--337},
	title = {Symmetry breaking and other phenomena in the optimization of eigenvalues for composite membranes},
	volume = {214},
	year = {2000},
	zbl = {0972.49030},
	zbmath = {1631054}}

@book{zbMATH01601796,
	author = {Lieb, Elliott H. and Loss, Michael},
	edition = {2nd ed.},
	fseries = {Graduate Studies in Mathematics},
	isbn = {0-8218-2783-9},
	issn = {1065-7339},
	language = {English},
	publisher = {Providence, RI: American Mathematical Society (AMS)},
	series = {Grad. Stud. Math.},
	title = {Analysis.},
	volume = {14},
	year = {2001},
	zbl = {0966.26002},
	zbmath = {1601796}}

@article{CasadoDiaz2,
	author = {Casado-D{\'\i}az, Juan},
	journal = {Calculus of Variations and Partial Differential Equations},
	number = {3},
	pages = {649--673},
	title = {Some smoothness results for the optimal design of a two-composite material which minimizes the energy},
	volume = {53},
	year = {2015}}

@article{zbMATH05204068,
	author = {Shahgholian, Henrik},
	doi = {10.1007/s00220-006-0160-8},
	fjournal = {Communications in Mathematical Physics},
	issn = {0010-3616},
	journal = {Commun. Math. Phys.},
	language = {English},
	number = {1},
	pages = {93--101},
	title = {The singular set for the composite membrane problem},
	volume = {271},
	year = {2007},
	zbl = {1157.35125},
	zbmath = {5204068}}

@article{Cox1990,
	author = {Steven J. Cox and Joyce R. McLaughlin},
	doi = {10.1007/bf01447325},
	journal = {Applied Mathematics {\&} Optimization},
	month = jul,
	number = {1},
	pages = {153--167},
	publisher = {Springer Science and Business Media {LLC}},
	title = {Extremal eigenvalue problems for composite membranes, I},
	url = {https://doi.org/10.1007/bf01447325},
	volume = {22},
	year = {1990}}

@incollection{zbMATH01588525,
	author = {Chanillo, S. and Grieser, D. and Kurata, K.},
	booktitle = {Differential geometric methods in the control of partial differential equations. Proceedings of the 1999 AMS-IMS-SIAM joint summer research conference, University of Colorado, Boulder, CO, USA, June 27--July 01, 1999},
	isbn = {0-8218-1927-5},
	language = {English},
	pages = {61--81},
	publisher = {Providence, RI: American Mathematical Society (AMS)},
	title = {The free boundary problem in the optimization of composite membranes},
	year = {2000},
	zbl = {0988.35124},
	zbmath = {1588525}}

@misc{arXiv:2605.00694,
	arxiv = {arXiv:2605.00694},
	author = {Lorenzo Ferreri and Idriss Mazari-Fouquer and Rapha{\"e}l Prunier},
	howpublished = {Preprint, {arXiv}:2605.00694 [math.{AP}] (2026)},
	title = {Unstable free boundary problems in optimal control theory: existence and regularity},
	url = {https://arxiv.org/abs/2605.00694},
	year = {2026}}
\end{document}